\documentclass[11pt,a4paper]{article}

\usepackage{enumitem}
\usepackage[T1]{fontenc}
\usepackage{amsmath,amssymb,amsthm}
\usepackage{mathtools}
\usepackage[margin=1.15in]{geometry}
\usepackage{microtype}
\usepackage[colorlinks=true,
linkcolor=blue,
citecolor=blue,
urlcolor=blue]{hyperref}

\newtheorem{theorem}{Theorem}[section]
\newtheorem{lemma}[theorem]{Lemma}

\newtheorem{corollary}[theorem]{Corollary}

\theoremstyle{definition}
\newtheorem{problem}[theorem]{Problem}

\usepackage{indentfirst}

\theoremstyle{remark}
\newtheorem{remark}[theorem]{Remark}

\newcommand{\N}{\mathbb{N}}
\newcommand{\Z}{\mathbb{Z}}
\newcommand{\Q}{\mathbb{Q}}
\newcommand{\R}{\mathbb{R}}
\newcommand{\CC}{\mathfrak{c}}

\newcommand{\supp}{\operatorname{supp}}
\newcommand{\doi}[1]{%
	\href{https://doi.org/#1}{doi:#1}}

\title{A Torsion-Free Abelian Group with No
	Archimedean Lattice Order}

\author{
	Yanqiao Jia\thanks{E-mail:
		\href{mailto:jiayq@buaa.edu.cn}{jiayq@buaa.edu.cn}},
	Xufeng Zhang, Yichuan Yang\thanks{Corresponding author. E-mail:
		\href{mailto:ycyang@buaa.edu.cn}{ycyang@buaa.edu.cn}}
}
\date{December 13, 2026}

\begin{document}
	
	\maketitle
	
	\begin{abstract}
		In 1942, Birkhoff asked whether every torsion-free
		abelian group admits an Archimedean lattice order,
		a problem subsequently raised by Weinberg and Conrad.
		We give a negative answer and show that the least
		cardinality of a counterexample is $(2^{\aleph_0})^+$,
		thereby establishing the optimality of Birkhoff's
		original cardinality bound.
		Moreover, counterexamples exist at every cardinality
		strictly greater than the continuum.
	\end{abstract}
	
	
	\smallskip
	

	\section{Introduction}
	
	In 1913, Levi~\cite{Levi1913} proved that a countable abelian group is torsion-free if and only if it admits a compatible total order. 
	In 1942, he established the general result, now known as the classical Levi's theorem~\cite{Levi1942} (see also~\cite{YangLevi} for a new proof).
	Equivalently, an abelian group is torsion-free if and only if it admits a lattice order~\cite[Corollary to Theorem~24, p.~313]{Birkhoff1942}.
	
	Nearly three decades later, in his foundational
	paper on lattice-ordered groups ($\ell$-groups for
	short), Birkhoff~\cite[p.~330]{Birkhoff1942} observed
	that every torsion-free abelian group of cardinality
	at most the continuum $\CC=2^{\aleph_0}$ can be
	embedded in the additive group of real numbers,
	and hence admits an Archimedean total order.
	By H\"older's theorem~\cite{Holder1901}, this
	cardinality bound is also necessary for the
	existence of an Archimedean total order.
	There is, however, no such cardinality restriction
	on Archimedean $\ell$-groups: for instance, free
	abelian groups of arbitrarily large rank admit
	Archimedean lattice orders.
	In the same paper, Birkhoff formulated the following
	Archimedean version of Levi's theorem
	\cite[Problem~9, p.~330]{Birkhoff1942}.
	
	\begin{problem}\label{prob:main}
		Does every torsion-free abelian group admit an
		Archimedean lattice order?
	\end{problem}
	
	The problem was subsequently raised by Weinberg
	\cite[5.2, p.~198]{Weinberg1963} and appeared as
	Problem~2 in the \emph{Black Swamp Problem Book}
	\cite{BlackSwamp}.
	In the proceedings of the 1988 conference on
	ordered algebraic structures, it was described
	as one of ``the oldest and toughest open problems
	about ordered groups''
	\cite[Problem~2, p.~264]{Martinez1989}.
	The commentator recalled having given erroneous
	proofs of an affirmative answer on at least
	two occasions.
	Following discussions with L\'aszl\'o Fuchs
	and Manfred Dugas, he became convinced that
	the answer was negative and that finding a
	counterexample would require
	``fancy set-theoretic fireworks''.
	Their remarkable insight into the likely
	negative answer is borne out by the
	construction in the present paper.
	
	The problem was later recorded by Kopytov and
	Medvedev, with attribution to P.~F.~Conrad, in
	the 2006 edition of the \emph{Kourovka Notebook}
	\cite[Problem~16.47, p.~106]{Kourovka2026}.
	It was also included as Problem~1.7 in the
	survey of open problems in ordered and orderable
	groups by Bludov, Glass, Kopytov and Medvedev
	\cite{BGKM2009}.
	
	In this paper, we give a negative answer to
	Problem~\ref{prob:main}, more than eight decades
	after its formulation.
	Moreover, we show that the cardinality bound
	observed by Birkhoff immediately before posing
	the problem is optimal: the least cardinality
	of a torsion-free abelian group admitting no
	Archimedean lattice order is precisely $\CC^+$,
	the successor cardinal of the continuum.
	
	In his investigation of free abelian $\ell$-groups,
	Weinberg proved that the free abelian $\ell$-group
	over a torsion-free abelian group $G$, equipped with
	the trivial order, is Archimedean
	\cite[Corollary~3.4]{Weinberg1963}.
	Consequently, every torsion-free abelian group can
	be embedded, as a group, in an Archimedean $\ell$-group.
	Weinberg's attempt to distinguish homomorphisms
	by means of Archimedean lattice orders on $G$
	itself led him back to Birkhoff's problem
	\cite[5.2, p.~198]{Weinberg1963}.
	
	For divisible torsion-free abelian groups, the
	answer to Problem~\ref{prob:main} is affirmative
	by virtue of their rational vector space structure.
	In fact, Weinberg obtained a stronger result in
	this case: the family of Archimedean lattice orders
	on a divisible torsion-free abelian group
	distinguishes homomorphisms in the sense
	of~\cite[Corollary~3.3]{Weinberg1963}.
	The abundance of Archimedean lattice orders on
	certain divisible groups can also be observed
	in the presence of additional algebraic operations.
	In answer to a question of Birkhoff and
	Pierce~\cite[p.~68]{BirkhoffPierce1956},
	Wilson~\cite[Theorem~1 and Corollary~1.2]{Wilson1976}
	constructed $2^{\CC}$ distinct non-total lattice
	orders on the real field.
	Yang~\cite[Corollary~2.7 and Theorem~2.10]{YangNonlinear2004}
	subsequently showed that these orders are
	Archimedean, thereby establishing that the
	real field admits exactly $2^{\CC}$ distinct
	non-total Archimedean lattice orders.
	
	The essential difficulty in extending the
	affirmative result from divisible groups to
	arbitrary torsion-free abelian groups was pointed
	out by Martinez~\cite[p.~436]{Martinez1971}:
	an Archimedean lattice order on the divisible hull
	of a group need not even induce a lattice order
	on the group itself.
	In his study of approximation by Archimedean
	lattice cones, Martinez raised the more general
	problem of determining which groups admit
	Archimedean lattice orders.
	This classification problem was subsequently
	listed by Fuchs in his monograph
	\emph{Abelian Groups}
	\cite[Problem~13.6, p.~528]{Fuchs2015}.
	
	The role of divisibility in realizing lattice
	operations on a prescribed underlying group
	also emerged in the work of Holland and
	Sz\'ekely~\cite{HollandSzekely1992}.
	They investigated the existence of lattice
	orders under which a given finite set of
	elements has a prescribed infimum.
	They obtained a complete characterization
	in the divisible case and illustrated the
	additional difficulties arising in the
	non-divisible case through a detailed
	analysis of $\Z^2$.
	
	These difficulties suggest considering weaker order structures in which not all lattice operations are required to exist. In connection with the study of Archimedean sublattices and the relationship between Archimedean properties and totality~\cite{YangEmbedding2003}, Yang~\cite[Theorem~3.1 and Corollary~3.7]{YangDirected2003} proved that torsion-free abelian groups are precisely the groups that admit a strongly first Archimedean isolated directed order, where isolation means that $ng\geq 0$ implies $g\geq 0$ for every $g\in G$ and every positive integer $n$. Here the strongly first Archimedean condition requires that for any strictly positive elements $x$ and $y$, there exists a positive integer $n$ such that $nx\geq y$. This condition is different from the Archimedean condition used by Birkhoff in formulating Problem~\ref{prob:main}, which we adopt throughout this paper~\cite[p.~313]{Birkhoff1942}:
	\[
	nx\leq y\text{ for all }n\geq 1
	\quad\Longrightarrow\quad x\leq 0
	\]
	for arbitrary elements $x$ and $y$. The existence of an Archimedean directed partial order in the weaker sense on every torsion-free abelian group was later reproved by Schlemmer~\cite[Theorem~34]{Schlemmer2014}.

	A weaker form of the existence of lattice operations
	is provided by the theory of almost $\ell$-groups,
	which arose in connection with almost GCD domains
	\cite{DumitrescuEtAl2001}.
	An almost $\ell$-group is a directed partially
	ordered abelian group in which, for any two
	elements $x$ and $y$, there exists a positive
	integer $n$ such that $nx\vee ny$ exists.
	Yang~\cite[Example~7.3.1]{YangThesis}
	\cite[Example~2.4]{YangAlmost} constructed an
	isolated Archimedean almost $\ell$-group which
	is not lattice-ordered.
	Moreover, he proved that an almost $\ell$-group
	$G$ is lattice-ordered if and only if it is
	isolated and satisfies the following divisibility
	condition: whenever $0\vee ng$ exists for
	$g\in G$ and a positive integer $n$, one has
	\[
	0\vee ng\in nG
	\]
	\cite[Proposition~3.5]{YangAlmost}.
	In particular, every isolated divisible almost
	$\ell$-group is an $\ell$-group
	\cite[Corollary~3.6]{YangAlmost}.
	
	The idea of using totality to obtain a negative
	answer to Problem~\ref{prob:main} goes back to
	Weinberg~\cite[5.2]{Weinberg1963}.
	He observed that if every nonzero pure subgroup
	of a torsion-free abelian group $G$ is
	indecomposable, then every lattice order on
	$G$ is total.
	Indeed, two disjoint nonzero positive elements
	would generate a subgroup whose purification
	splits as the direct sum of the purifications
	of the two cyclic subgroups.
	The existence of such a group of cardinality
	greater than the continuum would therefore
	give a negative answer to Birkhoff's problem
	by H\"older's theorem.
	
	In 1965, Armstrong~\cite{Armstrong1965}
	gave a negative answer to Weinberg's question
	for a class of torsion-free abelian groups
	strictly containing the class of homogeneous
	groups.
	In 1967, Griffith~\cite{Griffith1967}
	settled the question in full generality.
	He subsequently established a more general
	result: every torsion-free abelian group $G$
	contains a completely decomposable pure
	subgroup $C$ such that
	\[
	|G|\leq |C|^{\aleph_0}
	\]
	\cite[Theorem~3.2]{Griffith1968}.
	These results rule out the particular
	approach based on pure indecomposability
	suggested by Weinberg.
	
	Nevertheless, Weinberg's insightful idea of
	combining totality with H\"older's theorem
	provides the starting point for our approach.
	The key observation is that it suffices to
	consider Archimedean lattice orders rather
	than arbitrary lattice orders, and to force
	totality on a sufficiently large prescribed
	$\ell$-subgroup of the rational hull rather
	than on the entire group.
	By developing Weinberg's original idea in this
	direction, we obtain the following result.
	
	\begin{theorem}\label{thm:main}
		Let $\CC=2^{\aleph_0}$ and let $\CC^+$
		denote its successor cardinal.
		Then the following statements hold.
		\begin{enumerate}[label=(\arabic*)]
			\item Every torsion-free abelian group of
			cardinality at most $\CC$ admits an
			Archimedean total order, and hence an
			Archimedean lattice order.
			
			\item There exists a torsion-free abelian group
			of cardinality $\CC^+$ admitting no
			Archimedean lattice order.
		\end{enumerate}
		Consequently, the least cardinality of a
		torsion-free abelian group admitting no
		Archimedean lattice order is $\CC^+$.
	\end{theorem}
	
	Furthermore, our construction yields counterexamples
	of every cardinality $\lambda>\CC$
	(Corollary~\ref{cor:all-cardinalities}).
	Since free abelian groups of such cardinalities
	admit Archimedean lattice orders, cardinality
	alone no longer determines the existence of
	an Archimedean lattice order beyond the continuum.
	
	The first assertion of Theorem~\ref{thm:main}
	was already observed by Birkhoff~\cite[p.~330]{Birkhoff1942}.
	To prove the second, we start with a free abelian
	group $F$ of rank $\CC^+$ and construct a torsion-free
	abelian group $G$ of cardinality $\CC^+$ containing $F$.
	The divisibility properties of $G$ ensure that
	any lattice order on $G$, when extended to its
	rational hull, makes certain prescribed linear
	subspaces, including $\Q F$, into $\ell$-subgroups
	(Lemmas~\ref{lem:rational-hull}
	and~\ref{lem:prime-divisibility}).
	
	Inspired by the classical relationship between
	disjointness and totality in $\ell$-groups
	\cite{Birkhoff1942,YangZafrullah2011},
	we exploit the above restrictions on the lattice
	structure, together with the Archimedean property,
	to rule out the existence of two disjoint nonzero
	elements in $\Q F$
	(Lemmas~\ref{lem:graph-rigidity} and~\ref{lem:operators}).
	Consequently, $\Q F$ must be an Archimedean
	totally ordered group, contradicting H\"older's
	theorem since $|\Q F|=\CC^+>\CC$.
	
	Throughout this paper, all groups are assumed
	to be abelian and are written additively.
	All constructions and cardinality arguments
	are carried out in ZFC.
	
	\section{Proof of the Main Theorem}
	
	Recall that a lattice-ordered group
	(or $\ell$-group) is a group equipped with
	a lattice order invariant under translations.
	An $\ell$-group $G$ is said to be
	\emph{Archimedean} if, for all $x,y\in G$,
	\[
	nx\leq y \text{ for every } n\geq 1
	\quad\Longrightarrow\quad
	x\leq 0.
	\]
	
	By H\"older's theorem~\cite{Holder1901}, every
	Archimedean totally ordered group is isomorphic,
	as an ordered group, to an ordered subgroup of
	$(\R,+)$. In particular, every such group has
	cardinality at most $\CC$.
	
	For an element $a$ of an $\ell$-group, write
	\[
	a^+=a\vee 0,\qquad
	a^-=(-a)\vee 0,\qquad
	|a|=a^++a^-=a\vee(-a).
	\]
	We say that two elements $a$ and $b$ are
	\emph{disjoint}, and write $a\perp b$, if
	$|a|\wedge |b|=0$.
	
	For a torsion-free abelian group $G$, we denote
	its rational hull (or divisible hull)
	$\Q\otimes_{\Z}G$ by $\Q G$
	and identify $G$ with its canonical image.
	
		We first collect some standard facts about
	$\ell$-groups that will be used in the proof.
	For general background on $\ell$-groups,
	we refer to~\cite{AndersonFeil1988}.
	
	\begin{lemma}\label{lem:elementary}
		Let $G$ be an $\ell$-group.
		Then, for all $a,b\in G$ and every positive
		integer $n$, the following hold:
		\begin{align}
			a&=a^+-a^-,
			&
			a^+\wedge a^-&=0,
			\label{eq:positive-negative}\\
			(na)^+&=na^+,
			&
			|na|&=n|a|,
			\label{eq:integer-multiplication}\\
			|a+b|&\leq |a|+|b|,
			\label{eq:triangle}\\
			|a^+-b^+|&\leq |a-b|.
			\label{eq:lipschitz}
		\end{align}
		Moreover, multiplication by a positive integer
		preserves and reflects the order, and
		disjointness is preserved under multiplication
		by integers.
		A subgroup of $G$ is an $\ell$-subgroup
		if and only if it is closed under positive
		parts.
	\end{lemma}
	
	\begin{proof}
		By the classical representation theorem
		for abelian $\ell$-groups
		\cite[Chapter~XIV, Theorem~13]{Birkhoff1948},
		$G$ is isomorphic, as an $\ell$-group, to a
		subdirect product of totally ordered abelian
		groups. The stated identities, inequalities
		and properties of integer multiplication
		follow by coordinatewise verification.
		The assertion concerning $\ell$-subgroups
		follows from the identities
		$a\vee b=b+(a-b)^+$ and
		$a\wedge b=a-(a-b)^+$.
	\end{proof}
	
		The following lemma allows us to work in the
	rational hull of an $\ell$-group.
	
	\begin{lemma}\label{lem:rational-hull}
		Every lattice order on a torsion-free abelian
		group $G$ extends uniquely to a lattice order
		on its rational hull $V=\Q G$.
		If the original order is Archimedean, then
		so is the extended order.
		
		Moreover, multiplication by a positive
		rational number is an order automorphism
		of $V$, and disjointness is preserved
		under rational rescaling.
	\end{lemma}
	
	\begin{proof}
		The existence and uniqueness of the extended
		lattice order, as well as the preservation of
		the Archimedean property, are classical;
		see~\cite[Section~5, p.~401]{Conrad1973}.
		It remains to verify the additional assertions.
		
		By Lemma~\ref{lem:elementary}, multiplication
		by a positive integer is order-preserving
		and order-reflecting on $V$. Since $V=\Q G$ is a rational vector space,
		multiplication by a positive integer is bijective
		and hence an order automorphism of $V$.
		Taking inverses and compositions, we see that
		multiplication by any positive rational number
		is also an order automorphism of $V$.
		In particular, for every $g\in G$ and every
		positive integer $m$, we have
		\begin{equation}\label{eq:rational-positive}
			\left(\frac{g}{m}\right)^+
			=\frac{g^+}{m}.
		\end{equation}
		
		Finally, suppose that $x,y\in V$ satisfy
		$x\perp y$. For any $\lambda,\mu\in\Q$,
		choose a positive integer $n$ such that
		$n\lambda,n\mu\in\Z$.
		By Lemma~\ref{lem:elementary}, we have
		$(n\lambda)x\perp(n\mu)y$.
		Since multiplication by $1/n$ is an order
		automorphism of $V$, it follows that
		$\lambda x\perp\mu y$.
	\end{proof}
	
	The following lemma shows how the closure of
	certain rational subspaces under positive parts
	imposes restrictions on a rational linear map.
	No compatibility between the linear maps and
	the lattice order is assumed.
	
	\begin{lemma}\label{lem:graph-rigidity}
		Let $V$ be a rational vector space whose
		additive group is equipped with an
		Archimedean lattice order.
		Let $X$ and $Y$ be linear subspaces of $V$
		such that $X\cap Y=\{0\}$, let
		$j:X\to Y$ be a linear isomorphism,
		and let $T:X\to X$ be a linear map.
		
		Suppose that, for every $q,r\in\Z$,
		the subspace
		\[
		L_{q,r}
		=\{j(t)+qTt+rt:t\in X\}
		\]
		is closed under positive parts in $V$.
		Then, for every $x\in X$,
		\[
		x\perp Tx
		\quad\Longrightarrow\quad
		Tx=0.
		\]
	\end{lemma}
	
	\begin{proof}
		Fix $x\in X$ with $x\perp Tx$. For $q,r\in\mathbb Z$, put
		$h(q,r)=(j(x)+qTx+rx)^+$.
		
		\medskip
		\noindent\textbf{Step 1.}
		We show that there exist fixed elements $u,v,w\in V$,
		independent of $q$ and $r$, such that
		$h(q,0)=u+qv+q^2w$ for every $q\in\mathbb Z$.
		
		Put $D=h(q,r)-h(q,0)-h(0,r)+h(0,0)$.
		By \eqref{eq:lipschitz} and \eqref{eq:triangle}, we have
		\[
		\begin{aligned}
			|D|
			&\leq |h(q,r)-h(q,0)|+|h(0,r)-h(0,0)|\\
			&\leq 2|rx|.
		\end{aligned}
		\]
		Similarly, regrouping the four terms gives
		\[
		\begin{aligned}
			|D|
			&\leq |h(q,r)-h(0,r)|+|h(q,0)-h(0,0)|\\
			&\leq 2|qTx|.
		\end{aligned}
		\]
		Since $x\perp Tx$, it follows from
		Lemma~\ref{lem:elementary} that
		$0\leq |D|\leq 2|rx|\wedge 2|qTx|=0$.
		Consequently,
		\[
		h(q,r)+h(0,0)=h(q,0)+h(0,r).
		\]
		
		Since $j(x)+qTx+rx\in L_{q,r}$ and $L_{q,r}$ is closed
		under positive parts, we have $h(q,r)\in L_{q,r}$.
		Thus there exists a unique $t_{q,r}\in X$ such that
		\[
		h(q,r)=j(t_{q,r})+qTt_{q,r}+rt_{q,r},
		\]
		where uniqueness follows from $X\cap Y=\{0\}$ and
		the injectivity of $j$.
		
		Put $t=t_{0,0}$, $a_q=t_{q,0}-t$ and $b_r=t_{0,r}-t$.
		Substituting the corresponding expressions for
		$h(q,r)$, $h(0,0)$, $h(q,0)$ and $h(0,r)$ into
		$h(q,r)+h(0,0)=h(q,0)+h(0,r)$, we obtain
		\[
		\begin{aligned}
			&\underbrace{j(t_{q,r})+j(t)}_{\in Y}
			+\underbrace{qTt_{q,r}+rt_{q,r}}_{\in X}\\
			={}&\underbrace{j(t+a_q)+j(t+b_r)}_{\in Y}
			+\underbrace{qT(t+a_q)+r(t+b_r)}_{\in X}.
		\end{aligned}
		\]
		Since $X\cap Y=\{0\}$, every element of $X+Y$ has a unique
		decomposition as a sum of an element of $X$ and an element
		of $Y$. Equating the $Y$-components on both sides gives
		$j(t_{q,r})+j(t)=j(t+a_q)+j(t+b_r)$.
		By the linearity and injectivity of $j$, we obtain
		$t_{q,r}=t+a_q+b_r$.
		Similarly, equating the $X$-components gives
		\[
		qTt_{q,r}+rt_{q,r}=qT(t+a_q)+r(t+b_r).
		\]
		Substituting $t_{q,r}=t+a_q+b_r$ into this equality
		and simplifying yields $qTb_r+ra_q=0$.
		In particular, taking $r=1$ gives $a_q=qa$, where
		$a=-Tb_1$. Thus $t_{q,0}=t+qa$, and hence
		\[
		\begin{aligned}
			h(q,0)
			&=j(t+qa)+qT(t+qa)\\
			&=j(t)+q(j(a)+Tt)+q^2Ta.
		\end{aligned}
		\]
		Writing $u=j(t)$, $v=j(a)+Tt$ and $w=Ta$, we obtain
		\begin{equation}\label{eq:graph-polynomial}
			h(q,0)=u+qv+q^2w\qquad(q\in\mathbb Z).
		\end{equation}
		Note that $t=t_{0,0}$ and $a=-Tb_1$ are independent
		of the parameters $q$ and $r$, and hence so are $u,v,w$.
		
		\medskip
		\noindent\textbf{Step 2.}
		Using \eqref{eq:lipschitz}, the nonnegativity of $h(q,0)$
		and the Archimedean property, we show successively
		that $w=0$ and $v=0$ in \eqref{eq:graph-polynomial},
		and hence $h(q,0)=u$ for every $q\in\mathbb Z$.
		
		Since $u=h(0,0)=(j(x))^+$, it follows from
		\eqref{eq:lipschitz} and \eqref{eq:integer-multiplication}
		that $|h(\pm n,0)-u|\leq n|Tx|$ for every positive
		integer $n$. On the other hand, by
		\eqref{eq:graph-polynomial}, we have
		$h(n,0)+h(-n,0)-2u=2n^2w$. Hence, by
		\eqref{eq:integer-multiplication} and \eqref{eq:triangle},
		\[
		\begin{aligned}
			2n^2|w|
			&=|h(n,0)+h(-n,0)-2u|\\
			&\leq |h(n,0)-u|+|h(-n,0)-u|\\
			&\leq 2n|Tx|.
		\end{aligned}
		\]
		By Lemma~\ref{lem:elementary}, multiplication by a
		positive integer reflects the order, so
		$n|w|\leq |Tx|$ for every positive integer $n$.
		The Archimedean property therefore implies $|w|\leq0$,
		and hence $w=0$.
		
		Consequently, \eqref{eq:graph-polynomial} reduces to
		$h(q,0)=u+qv$ for every $q\in\mathbb Z$.
		Since $h(q,0)\geq0$, we have $u+nv\geq0$ and
		$u-nv\geq0$ for every positive integer $n$.
		It follows from \eqref{eq:integer-multiplication} that
		\[
		n|v|=nv\vee(-nv)\leq u.
		\]
		By the Archimedean property, $|v|\leq0$, and hence $v=0$.
		Therefore,
		\begin{equation}\label{eq:graph-constancy}
			h(q,0)=u\qquad(q\in\mathbb Z).
		\end{equation}
		
		\medskip
		\noindent\textbf{Step 3.}
		We show that \eqref{eq:graph-constancy} implies
		$n|Tx|\leq u-j(x)$ for every positive integer $n$,
		from which $Tx=0$ follows by the Archimedean property.
		
		By the definition of $h(q,0)$ and \eqref{eq:graph-constancy},
		we have
		\[
		j(x)+qTx\leq (j(x)+qTx)^+=h(q,0)=u
		\]
		for every $q\in\mathbb Z$. In particular, taking
		$q=n$ and $q=-n$ gives $nTx\leq u-j(x)$ and
		$-nTx\leq u-j(x)$ for every positive integer $n$.
		Therefore, by \eqref{eq:integer-multiplication},
		\[
		n|Tx|=nTx\vee(-nTx)\leq u-j(x).
		\]
		A final application of the Archimedean property gives
		$|Tx|\leq0$, and hence $Tx=0$, as desired.
	\end{proof}
	
	We now construct a sufficiently large family
	of linear maps to which
	Lemma~\ref{lem:graph-rigidity} can be applied
	simultaneously.
	
	\begin{lemma}\label{lem:operators}
		Let $\kappa=\CC^+$ be the successor cardinal of
		the continuum $\CC=2^{\aleph_0}$, regarded as an
		initial ordinal. Put
		\[
		F=\bigoplus_{\alpha<\kappa}\Z e_\alpha,
		\qquad
		\Q F=\bigoplus_{\alpha<\kappa}\Q e_\alpha,
		\]
		where $e_\alpha$ denotes the vector whose
		$\alpha$-th coordinate is $1$ and whose other
		coordinates are $0$.
		For each nonzero $x=(x_\alpha)_{\alpha<\kappa} \in\Q F$,
		put $\ell(x)=\max\supp(x)$, where
		$\supp(x)=\{\alpha<\kappa:x_\alpha\neq0\}$.
		
		Then there exists a family of $\Q$-linear maps
		$(T_\eta)_{\eta\in 2^{\N}}$ from $\Q F$ to $\Q F$,
		where $2^{\N}=\{0,1\}^{\N}$, such that:
		\begin{enumerate}[label=(\arabic*)]
			\item $T_\eta(F)\subseteq F$ for every
			$\eta\in 2^{\N}$.
			
			\item Whenever $x,y \in\Q F\setminus\{0\}$ satisfy
			$\ell(x)\geq\ell(y)$, there exists
			$\eta\in 2^{\N}$ such that
			$T_\eta x\in\Q y\setminus\{0\}$.
		\end{enumerate}
	\end{lemma}
	
	\begin{proof}
		\textbf{Step 1.}
		We construct a family of $\Q$-linear maps
		$T_{E,p,\xi}:\Q F\to\Q F$ by prescribing their values
		on the basis $\{e_\alpha:\alpha<\kappa\}$.
		
		For each $\alpha<\kappa$, since $\kappa=\CC^+$,
		we have $|\alpha+1|\leq\CC$. Every element of
		$\bigoplus_{\beta\leq\alpha}\Z e_\beta$ is a finite
		integer linear combination of the basis elements
		$e_\beta$ with $\beta\leq\alpha$. Hence
		\[
		\left|\bigoplus_{\beta\leq\alpha}\Z e_\beta\right|
		\leq\sum_{n<\omega}|\alpha+1|^n\cdot\aleph_0^n
		\leq\CC.
		\]
		We may therefore choose a family
		$(v_{\alpha,\xi})_{\xi<\CC}$ enumerating, with
		repetitions allowed, all elements of
		$\bigoplus_{\beta\leq\alpha}\Z e_\beta$.
		
		Since $2^{\CC}\geq\CC^+=\kappa$, we may also choose
		pairwise distinct functions
		$d_\alpha:\CC\to\{0,1\}$ for $\alpha<\kappa$.
		For each finite subset $E\subseteq\CC$, each function
		$p:E\to\{0,1\}$, and each $\xi<\CC$, define a
		$\Q$-linear map $T_{E,p,\xi}:\Q F\to\Q F$ by
		prescribing its values on the basis as follows:
		\begin{equation}\label{eq:operator-definition}
			T_{E,p,\xi}e_\alpha
			=
			\begin{cases}
				v_{\alpha,\xi}, & \text{if }d_\alpha|_E=p,\\
				0, & \text{otherwise}.
			\end{cases}
		\end{equation}
		These values uniquely determine a $\Q$-linear map
		on $\Q F$.
		
		\medskip
		\noindent\textbf{Step 2.}
		We show that every $T_{E,p,\xi}$ maps $F$ into itself
		and that the set of triples $(E,p,\xi)$ has cardinality
		$\CC$, so that the family can be indexed by $2^{\N}$.
		
		By \eqref{eq:operator-definition},
		$T_{E,p,\xi}e_\alpha\in F$ for every $\alpha<\kappa$.
		Since every element of $F$ is a finite integer linear
		combination of these basis elements, the linearity
		of $T_{E,p,\xi}$ gives $T_{E,p,\xi}(F)\subseteq F$.
		
		For each nonnegative integer $n$, there are at most
		$\CC^n$ finite subsets $E\subseteq\CC$ of cardinality
		$n$, exactly $2^n$ functions $p:E\to\{0,1\}$ for each
		such $E$, and $\CC$ choices of $\xi$. Thus the number
		of triples $(E,p,\xi)$ is at most
		\[
		\sum_{n<\omega}\CC^n\cdot 2^n\cdot\CC=\CC.
		\]
		On the other hand, fixing $E=\varnothing$ and varying
		$\xi<\CC$ gives $\CC$ distinct triples. Hence the set
		of triples has cardinality exactly $\CC$.
		Since $|2^{\N}|=\CC$, the resulting family can be
		reindexed as $(T_\eta)_{\eta\in 2^{\N}}$,
		which satisfies condition~(1).
		
		\medskip
		\noindent\textbf{Step 3.}
		We verify condition~(2), namely, that for any
		$x,y\in\Q F\setminus\{0\}$ with $\ell(x)\geq\ell(y)$,
		there exists a triple $(E,p,\xi)$ such that
		$T_{E,p,\xi}x\in\Q y\setminus\{0\}$.
		
		Put $\alpha=\ell(x)$ and write
		$x=\sum_{\beta\in\supp(x)}x_\beta e_\beta$.
		In particular, $x_\alpha\neq0$.
		Since the functions $d_\beta$ are pairwise distinct,
		for each $\beta\in\supp(x)\setminus\{\alpha\}$,
		we may choose $\gamma_\beta<\CC$ such that
		$d_\alpha(\gamma_\beta)\neq d_\beta(\gamma_\beta)$.
		Put
		\[
		E=\{\gamma_\beta:
		\beta\in\supp(x)\setminus\{\alpha\}\}.
		\]
		Then $E$ is finite and $d_\alpha|_E\neq d_\beta|_E$
		for every $\beta\in\supp(x)\setminus\{\alpha\}$.
		Setting $p=d_\alpha|_E$, we obtain from
		\eqref{eq:operator-definition} that
		\[
		T_{E,p,\xi}e_\beta
		=
		\begin{cases}
			v_{\alpha,\xi}, & \text{if }\beta=\alpha,\\
			0, & \text{otherwise},
		\end{cases}
		\qquad \beta\in\supp(x).
		\]
		Consequently, by linearity,
		$T_{E,p,\xi}x=x_\alpha v_{\alpha,\xi}$ for every
		$\xi<\CC$.
		
		Choose a positive integer $m$ such that $my\in F$.
		Since $\ell(y)\leq\alpha$ and multiplication by $m$
		does not change the support of $y$, we have
		$my\in\bigoplus_{\beta\leq\alpha}\Z e_\beta$.
		By the choice of the family $(v_{\alpha,\xi})_{\xi<\CC}$,
		there exists $\xi<\CC$ such that $v_{\alpha,\xi}=my$.
		For this choice of $\xi$, we obtain
		\[
		T_{E,p,\xi}x=x_\alpha v_{\alpha,\xi}
		=x_\alpha my\in\Q y\setminus\{0\},
		\]
		where the last inclusion follows from $x_\alpha\neq0$,
		$m>0$ and $y\neq0$. This proves condition~(2).
	\end{proof}
	
	Inspired by the ingenious use of divisibility
	properties in the constructions of Fuchs
	\cite[Chapter~12, Example~4.4]{Fuchs2015}
	and Dugas~\cite[proofs of Theorems~4.5
	and~4.6]{Dugas2004},
	we use divisibility at distinct primes to
	encode prescribed rational subspaces into
	the algebraic structure of a torsion-free
	abelian group.
	In fact, Fuchs's example is a finite-rank
	special case of the group construction
	in the following lemma.
	The lemma shows how this technique can be
	used to constrain the possible lattice orders
	of the resulting group.
	
	\begin{lemma}\label{lem:prime-divisibility}
		Let $B$ be a free abelian group,
		let $V=\Q B$, and let $\mathcal M$
		be an at most countable family of direct
		summands of $B$.
		Assign a distinct prime $p_M$ to each
		$M\in\mathcal M$ and define
		\begin{equation}\label{eq:encoded-group}
			G
			=
			B+\sum_{M\in\mathcal M}
			\sum_{n\geq 1}p_M^{-n}M
			\subseteq V,
		\end{equation}
		where all sums are algebraic sums of
		subgroups.
		
		For each $M\in\mathcal M$, put
		\[
		D_{p_M}(G)=\bigcap_{n\geq 1}p_M^nG.
		\]
		Then
		\begin{equation}\label{eq:divisibility-recovery}
			\Q D_{p_M}(G)=\Q M.
		\end{equation}
		
		In particular, every lattice order on $G$
		induces, through its extension to $V$,
		a lattice order under which each
		$\Q M$ is an $\ell$-subgroup of $V$.
	\end{lemma}
	
	\begin{proof}
		Fix $M\in\mathcal M$ and put $p=p_M$.
		Since $p^{-n}M\subseteq G$ for every positive integer $n$,
		we have $M\subseteq p^nG$ for every $n\geq1$, and hence
		$M\subseteq D_p(G)$.
		Thus, to establish \eqref{eq:divisibility-recovery},
		it remains to prove that $D_p(G)\subseteq\Q M$.
		
		Since $M$ is a direct summand of $B$, there exists a
		subgroup $C$ such that $B=M\oplus C$.
		As a subgroup of the free abelian group $B$, the group
		$C$ is itself free abelian.
		Moreover, taking rational spans gives
		$V=\Q M\oplus\Q C$.
		Let $\pi:V\to\Q C$ be the rational linear projection
		associated with this decomposition.
		Then $\pi(B)=C$ and $\ker\pi=\Q M$.
		Therefore, proving $D_p(G)\subseteq\Q M$ is equivalent
		to proving that
		\[
		\pi(D_p(G))=\{0\}.
		\]
		Since
		\[
		\pi(D_p(G))
		=\pi\left(\bigcap_{n\geq1}p^nG\right)
		\subseteq\bigcap_{n\geq1}p^n\pi(G),
		\]
		it suffices to show that
		$\bigcap_{n\geq1}p^n\pi(G)=\{0\}$.
		To this end, put
		\[
		\Z_{(p)}=\left\{\frac{a}{b}\in\Q:
		a,b\in\Z,\ b\neq0,\ p\nmid b\right\},
		\]
		and let $\Z_{(p)}C$ denote the $\Z_{(p)}$-linear span
		of $C$ in $\Q C$.
		We shall show that
		\begin{equation}\label{eq:localized-projection}
			\pi(G)\subseteq\Z_{(p)}C
			\qquad\text{and}\qquad
			\bigcap_{n\geq1}p^n\Z_{(p)}C=\{0\}.
		\end{equation}
		
		For the first assertion, we have
		$\pi(B)=C\subseteq\Z_{(p)}C$ and
		$\pi(p^{-n}M)=p^{-n}\pi(M)=\{0\}$
		for every $n\geq1$.
		For each $N\in\mathcal M\setminus\{M\}$,
		since $\pi(N)\subseteq C$ and $p_N\neq p$,
		we have $p_N^{-n}\in\Z_{(p)}$, and hence
		$\pi(p_N^{-n}N)=p_N^{-n}\pi(N)\subseteq\Z_{(p)}C$.
		It follows from \eqref{eq:encoded-group} that
		$\pi(G)\subseteq\Z_{(p)}C$.
		
		For the second assertion, suppose that there exists
		a nonzero element
		$z\in\bigcap_{n\geq1}p^n\Z_{(p)}C$.
		Since $C$ is free abelian, choosing a basis of $C$
		allows us to express $z$ uniquely as a finite linear
		combination of basis elements with coefficients in
		$\Z_{(p)}$.
		Let $a/b$ be a nonzero coefficient, where
		$a,b\in\Z$, $b\neq0$ and $p\nmid b$.
		By the uniqueness of the basis representation,
		$a/b\in p^n\Z_{(p)}$ for every $n\geq1$.
		Thus, for each $n\geq1$, there exist integers $s,t$
		with $t\neq0$ and $p\nmid t$ such that
		$a/b=p^ns/t$, or equivalently, $at=p^nbs$.
		Since $p\nmid t$, we obtain $p^n\mid a$.
		As $n$ is arbitrary, this forces $a=0$,
		a contradiction.
		This proves the second assertion.
		
		Combining the two assertions in
		\eqref{eq:localized-projection}, we obtain
		\[
		\pi(D_p(G))
		\subseteq\bigcap_{n\geq1}p^n\pi(G)
		\subseteq\bigcap_{n\geq1}p^n\Z_{(p)}C
		=\{0\}.
		\]
		Consequently, $D_p(G)\subseteq\ker\pi=\Q M$.
		Together with $M\subseteq D_p(G)$, this yields
		\[
		M\subseteq D_p(G)\subseteq\Q M,
		\]
		and taking rational spans proves
		\eqref{eq:divisibility-recovery}.
		
		Finally, suppose that $G$ is equipped with a lattice
		order. Since $B\subseteq G\subseteq\Q B$, we have
		$\Q G=V$, and by Lemma~\ref{lem:rational-hull},
		the lattice order on $G$ extends uniquely to $V$.
		By \eqref{eq:divisibility-recovery} and
		Lemma~\ref{lem:elementary}, it remains to show that
		$\Q D_p(G)$ is closed under positive parts.
		For every positive integer $n$,
		Lemma~\ref{lem:elementary} gives
		$(p^ng)^+=p^ng^+$ for all $g\in G$.
		Hence each $p^nG$ is closed under positive parts,
		and so is their intersection $D_p(G)$.
		Every element of $\Q D_p(G)$ can be written as
		$d/m$, where $d\in D_p(G)$ and $m$ is a positive
		integer. By \eqref{eq:rational-positive},
		\[
		\left(\frac{d}{m}\right)^+
		=\frac{d^+}{m}\in\Q D_p(G).
		\]
		Thus $\Q D_p(G)$ is closed under positive parts,
		as required.
	\end{proof}
	
	We are now ready to prove the main theorem.
	
	\begin{proof}[Proof of Theorem~\ref{thm:main}]
		Assertion~(1) was already observed by Birkhoff~\cite[p.~330]{Birkhoff1942}. We proceed to prove assertion~(2).
		
		\medskip
		\noindent\textbf{Step 1.}
		We construct a torsion-free abelian group $G$
		of cardinality $\kappa=\CC^+$.
		
		Let
		\[
		F=\bigoplus_{\alpha<\kappa}\Z e_\alpha,
		\qquad
		\Q F=\bigoplus_{\alpha<\kappa}\Q e_\alpha.
		\]
		Let $(T_\eta)_{\eta\in 2^{\N}}$ be the family of
		$\Q$-linear maps from $\Q F$ to itself given by
		Lemma~\ref{lem:operators}.
		
		For each $\eta\in 2^{\N}$, take a copy $F_\eta$ of $F$,
		and form the external direct sum
		\[
		B=F\oplus\bigoplus_{\eta\in 2^{\N}}F_\eta.
		\]
		Since each summand is free abelian, so is $B$.
		We identify $F$ and each $F_\eta$ with their canonical
		images in $B$, so that they are independent direct
		summands of $B$. Taking the rational hull of $B$ gives
		\[
		V=\Q B=\Q F\oplus
		\bigoplus_{\eta\in 2^{\N}}\Q F_\eta.
		\]
		In particular, $\Q F\cap\Q F_\eta=\{0\}$ for every
		$\eta\in 2^{\N}$, and
		$\Q F_\eta\cap\Q F_\nu=\{0\}$ whenever $\eta\neq\nu$.
		For each $\eta\in 2^{\N}$, fix a $\Q$-linear isomorphism
		$j_\eta:\Q F\to\Q F_\eta$ such that
		$j_\eta(F)=F_\eta$.
		
		Let $2^{<\N}$ denote the set of all finite binary
		sequences. For $s\in 2^{<\N}$ and $\eta\in 2^{\N}$,
		write $\eta\supseteq s$ if $s$ is an initial segment
		of $\eta$.
		For each $s\in 2^{<\N}$ and $q,r\in\Z$, define
		\[
		M_{s,q,r}
		=
		\left\{
		\sum_{\eta\supseteq s}
		\bigl(j_\eta(t_\eta)+qT_\eta t_\eta+rt_\eta\bigr):
		\begin{array}{l}
			t_\eta\in F,\\
			\text{only finitely many }t_\eta\text{ are nonzero}
		\end{array}
		\right\}.
		\]
		Since $j_\eta(F)=F_\eta$ and $T_\eta(F)\subseteq F$,
		we have $M_{s,q,r}\subseteq B$.
		Moreover, $M_{s,q,r}$ contains zero and is closed
		under subtraction by the linearity of $j_\eta$
		and $T_\eta$, since the difference of two families
		with only finitely many nonzero terms again has
		only finitely many nonzero terms.
		Thus $M_{s,q,r}$ is a subgroup of $B$.
		
		We claim that $M_{s,q,r}$ is a direct summand of $B$,
		with complement
		\[
		C_s=F\oplus
		\bigoplus_{\eta\not\supseteq s}F_\eta.
		\]
		Indeed, let $z\in M_{s,q,r}\cap C_s$ and write
		\[
		z=\sum_{\eta\supseteq s}
		\bigl(j_\eta(t_\eta)+qT_\eta t_\eta+rt_\eta\bigr),
		\]
		where $t_\eta\in F$ and only finitely many
		$t_\eta$ are nonzero.
		Since $z\in C_s$, its component in $F_\eta$ is zero
		for every $\eta\supseteq s$.
		By the uniqueness of the direct sum decomposition
		of $B$, we have $j_\eta(t_\eta)=0$ for every such
		$\eta$. The injectivity of $j_\eta$ gives $t_\eta=0$,
		and hence $z=0$.
		This proves $M_{s,q,r}\cap C_s=\{0\}$.
		
		To see that $M_{s,q,r}+C_s=B$, let $b\in B$ and write
		\[
		b=f+\sum_{\eta\supseteq s}f_\eta
		+\sum_{\eta\not\supseteq s}f_\eta,
		\]
		where $f\in F$, $f_\eta\in F_\eta$, and only finitely
		many $f_\eta$ are nonzero.
		For each $\eta\supseteq s$, put
		$t_\eta=j_\eta^{-1}(f_\eta)\in F$.
		Since only finitely many $t_\eta$ are nonzero,
		the element
		\[
		m=\sum_{\eta\supseteq s}
		\bigl(j_\eta(t_\eta)+qT_\eta t_\eta+rt_\eta\bigr)
		\]
		belongs to $M_{s,q,r}$.
		Moreover, since $T_\eta(F)\subseteq F$, we have
		\[
		b-m=
		\underbrace{f-\sum_{\eta\supseteq s}
			(qT_\eta t_\eta+rt_\eta)}_{\in F}
		+
		\underbrace{\sum_{\eta\not\supseteq s}f_\eta}
		_{\in\bigoplus_{\eta\not\supseteq s}F_\eta}
		\in C_s.
		\]
		Thus $b=m+(b-m)\in M_{s,q,r}+C_s$.
		Consequently, $B=M_{s,q,r}\oplus C_s$, as claimed.
		
		Now consider the family of direct summands of $B$
		given by
		\[
		\mathcal M=\{F\}\cup
		\{M_{s,q,r}:s\in 2^{<\N},\ q,r\in\Z\}.
		\]
		Since both $2^{<\N}$ and $\Z$ are countable,
		$\mathcal M$ is at most countable.
		Assign a distinct prime $p_M$ to each $M\in\mathcal M$
		and define, as in Lemma~\ref{lem:prime-divisibility},
		\begin{equation}\label{eq:counterexample}
			G=B+\sum_{M\in\mathcal M}
			\sum_{n\geq1}p_M^{-n}M\subseteq V.
		\end{equation}
		
		As an additive subgroup of the rational vector
		space $V=\Q B$, the group $G$ is torsion-free abelian.
		Moreover, since $F\subseteq G\subseteq V$, we have
		$|F|\leq|G|\leq|V|$. Clearly, $|F|=\kappa$.
		Since $|2^{\N}|=\CC$ and each of $\Q F$ and
		$\Q F_\eta$ has dimension $\kappa$, we have
		$\dim_{\Q}V=\kappa+\CC\cdot\kappa=\kappa$.
		As $\Q$ is countable and $\kappa$ is infinite,
		$|V|=\kappa$. Hence $|G|=\kappa=\CC^+$.
		
		\medskip
		\noindent\textbf{Step 2.}
		Suppose, towards a contradiction, that $G$ admits
		an Archimedean lattice order. We show that $\Q F$
		is an Archimedean totally ordered group under the
		restriction of the extended order on $V=\Q G$.
		
		Since $B\subseteq G\subseteq V=\Q B$, we have
		$\Q G=V$. By Lemma~\ref{lem:rational-hull},
		the lattice order on $G$ extends to an Archimedean
		lattice order on $V=\Q G$.
		Moreover, by Lemma~\ref{lem:prime-divisibility},
		$\Q F$ and all the subspaces $\Q M_{s,q,r}$
		with $s\in 2^{<\N}$ and $q,r\in\Z$
		are $\ell$-subgroups of $V=\Q G$.
		
		To apply Lemma~\ref{lem:graph-rigidity}, we first show
		that for every $\eta\in 2^{\N}$ and $q,r\in\Z$,
		the subspace
		\[
		L_{\eta,q,r}
		=\{j_\eta(t)+qT_\eta t+rt:t\in\Q F\}
		\]
		is an $\ell$-subgroup of $V=\Q G$.
		To this end, we claim that
		\begin{equation}\label{eq:graph-recovery}
			L_{\eta,q,r}
			=\bigcap_{k\geq1}\Q M_{\eta|_k,q,r},
		\end{equation}
		where $\eta|_k$ denotes the initial segment of
		$\eta$ of length $k$.
		
		First note that, by taking rational spans in the
		definition of $M_{s,q,r}$, we obtain
		\[
		\Q M_{s,q,r}
		=
		\left\{
		\sum_{\nu\supseteq s}
		\bigl(j_\nu(t_\nu)+qT_\nu t_\nu+rt_\nu\bigr):
		\begin{array}{l}
			t_\nu\in\Q F,\\
			\text{only finitely many }t_\nu\text{ are nonzero}
		\end{array}
		\right\}.
		\]
		Indeed, every rational linear combination of
		elements of $M_{s,q,r}$ has this form by linearity.
		Conversely, multiplying an element of the displayed
		set by a common positive integer denominator of
		the finitely many nonzero $t_\nu$ gives an element
		of $M_{s,q,r}$.
		
		Now let $z\in\bigcap_{k\geq1}\Q M_{\eta|_k,q,r}$.
		In particular, since $z\in\Q M_{\eta|_1,q,r}$,
		we may write
		\[
		z=\sum_{\nu\supseteq\eta|_1}
		\bigl(j_\nu(t_\nu)+qT_\nu t_\nu+rt_\nu\bigr),
		\]
		where $t_\nu\in\Q F$ and only finitely many
		$t_\nu$ are nonzero.
		For each $\nu\supseteq\eta|_1$ with $\nu\neq\eta$,
		there exists a positive integer $k$ such that
		$\nu\not\supseteq\eta|_k$.
		Since $z\in\Q M_{\eta|_k,q,r}$, its component in
		$\Q F_\nu$ must be zero.
		By the uniqueness of the direct sum decomposition
		of $V=\Q B$, we have $j_\nu(t_\nu)=0$, and the
		injectivity of $j_\nu$ gives $t_\nu=0$.
		Thus all terms corresponding to $\nu\neq\eta$
		vanish, and we obtain
		\[
		z=j_\eta(t_\eta)+qT_\eta t_\eta+rt_\eta
		\in L_{\eta,q,r}.
		\]
		The converse inclusion follows directly from the
		definitions, since $\eta\supseteq\eta|_k$ for every
		$k\geq1$. This proves \eqref{eq:graph-recovery}.
		
		Since each $\Q M_{\eta|_k,q,r}$ is an
		$\ell$-subgroup of $V=\Q G$ and arbitrary
		intersections of $\ell$-subgroups are again
		$\ell$-subgroups, it follows that every
		$L_{\eta,q,r}$ is an $\ell$-subgroup of $V=\Q G$,
		and hence is closed under positive parts.
		Moreover, $\Q F\cap\Q F_\eta=\{0\}$ for every
		$\eta\in 2^{\N}$.
		Therefore, Lemma~\ref{lem:graph-rigidity} applied
		to $j_\eta$ and $T_\eta$ gives
		\begin{equation}\label{eq:disjointness-obstruction}
			x\perp T_\eta x
			\quad\Longrightarrow\quad T_\eta x=0
		\end{equation}
		for every $x\in\Q F$ and every $\eta\in 2^{\N}$.
		
		We now show that $\Q F$ contains no pair of disjoint
		nonzero elements.
		Suppose otherwise, and take nonzero $x,y\in\Q F$
		with $x\perp y$. Interchanging $x$ and $y$ if
		necessary, we may assume that $\ell(x)\geq\ell(y)$.
		By Lemma~\ref{lem:operators}, there exists
		$\eta\in 2^{\N}$ such that
		$T_\eta x\in\Q y\setminus\{0\}$.
		Since disjointness is preserved under rational
		rescaling by Lemma~\ref{lem:rational-hull},
		we have $x\perp T_\eta x$.
		It follows from \eqref{eq:disjointness-obstruction}
		that $T_\eta x=0$, a contradiction.
		
		Since $\Q F$ is an $\ell$-subgroup of $V=\Q G$,
		for every $x\in\Q F$, we have $x^+,x^-\in\Q F$
		and $x^+\perp x^-$. Hence either $x^+=0$ or
		$x^-=0$, so that $x\leq0$ or $x\geq0$.
		Thus $\Q F$ is totally ordered.
		
		Consequently, $\Q F$, with the restriction of the
		Archimedean lattice order on $V=\Q G$, is an
		Archimedean totally ordered group.
		By H\"older's theorem~\cite{Holder1901},
		it is order-isomorphic to a subgroup of $(\R,+)$,
		and hence $|\Q F|\leq\CC$.
		This contradicts the fact that $|\Q F|=\kappa=\CC^+$.
		
		Therefore, the torsion-free abelian group $G$
		defined by \eqref{eq:counterexample} has cardinality
		$\CC^+$ and admits no Archimedean lattice order.
		This completes the proof.
	\end{proof}
	
	\begin{remark}
		Griffith~\cite[Theorem~3.2]{Griffith1968} proved that every torsion-free abelian group $G$ contains a completely decomposable pure subgroup $C$ such that $|G|\leq |C|^{\aleph_0}$. Since $\CC^{\aleph_0}=\CC$, we necessarily have $|C|=|G|$ whenever $|G|=\CC^+$. Every completely decomposable torsion-free abelian group, being a direct sum of rank-one groups, admits an Archimedean lattice order under the coordinatewise ordering. Thus every counterexample of cardinality $\CC^+$ contains a completely decomposable pure subgroup of the same cardinality that admits an Archimedean lattice order.
	\end{remark}
	
	\begin{corollary}\label{cor:all-cardinalities}
		For every cardinal $\lambda>\CC$, there exist
		torsion-free abelian groups $G_1$ and $G_2$,
		both of cardinality $\lambda$, such that
		$G_1$ admits an Archimedean lattice order,
		whereas $G_2$ admits no Archimedean lattice order.
	\end{corollary}
	
	\begin{proof}
		Let $G_1$ be a free abelian group of rank
		$\lambda$. Equipped with the coordinatewise
		order with respect to a free basis, $G_1$
		is an Archimedean $\ell$-group of cardinality
		$\lambda$.
		
		To construct $G_2$, let $G$, $B$ and $\mathcal M$
		be as in the proof of Theorem~\ref{thm:main},
		and let $H$ be a free abelian group of
		rank $\lambda$. Put $B'=B\oplus H$.
		Since every $M\in\mathcal M$ is a direct summand
		of $B$, it is also a direct summand of $B'$.
		Using the same primes $p_M$, we obtain
		\[
		G_2=B'+\sum_{M\in\mathcal M}
		\sum_{n\geq1}p_M^{-n}M=G\oplus H.
		\]
		Clearly, $G_2$ is a torsion-free abelian group
		of cardinality $\lambda$.
		Moreover, Lemma~\ref{lem:prime-divisibility}
		still applies to $B'$ and $\mathcal M$.
		Thus the argument in Step~2 of the proof of
		Theorem~\ref{thm:main} applies without change,
		showing that $G_2$ admits no Archimedean
		lattice order.
	\end{proof}
	
	\section{Conclusion}
	
	Theorem~\ref{thm:main} gives a negative answer to the problem posed by Birkhoff in 1942~\cite[Problem~9, p.~330]{Birkhoff1942} and subsequently raised by Weinberg and Conrad. 
	The same problem appears as Problem~2
	in~\cite{Martinez1989}, Problem~1.7
	in~\cite{BGKM2009}, and Problem~16.47
	in the \emph{Kourovka Notebook}~\cite{Kourovka2026}.
	By establishing in ZFC that the least cardinality of a torsion-free abelian group admitting no Archimedean lattice order is $(2^{\aleph_0})^+$, we show that Birkhoff's original cardinality bound is optimal.
	
	Moreover, Corollary~\ref{cor:all-cardinalities}
	shows that, beyond the continuum, cardinality
	alone does not determine the existence of an
	Archimedean lattice order.
	Our construction also illustrates how the
	divisibility structure of an abstract abelian group
	can impose restrictions on its possible lattice
	orders.
	
	Although Birkhoff's problem is now settled,
	the more general classification problem raised
	by Martinez~\cite[p.~436]{Martinez1971}
	and subsequently recorded by
	Fuchs~\cite[Problem~13.6, p.~528]{Fuchs2015}
	remains open: to characterize those torsion-free
	abelian groups that admit an Archimedean lattice
	order.
	The interplay between divisibility and lattice
	operations may provide a useful perspective
	for further investigation of this problem.
	
	\section*{Declaration of AI assistance}
	
	The authors directed the mathematical investigation, personally checked each step of the proof, refined the mathematical arguments, conducted the literature review, and prepared the manuscript with AI assistance.
	
	OpenAI's ChatGPT was used to assist in exploring possible approaches and developing the counterexample and its proof.
	
	As an additional verification, the main theorem was formalized in Lean~4, and the formalization successfully passed both Lean kernel checking and Comparator verification, relying only on the three standard Lean axioms: \texttt{propext}, \texttt{Classical.choice}, and \texttt{Quot.sound}. The complete formalization and verification records are available in the \href{https://github.com/vilsaya/Archimedean-Lattice-Orders}{GitHub repository}.
	
	The authors take full responsibility for the mathematical correctness of the results, the accuracy of the references, and the final content of the manuscript.

\end{document}